\documentclass[12pt,reqno]{amsart}
\ifx\pdfsuppressptexinfo\undefined\else\pdfsuppressptexinfo=-1\fi
\usepackage{amsmath,amsthm,amssymb}
\usepackage{enumitem}
\usepackage{array}
\usepackage{needspace}
\usepackage{placeins}
\usepackage[hmargin=1.15in,vmargin=1.15in]{geometry}
\usepackage[colorlinks,linkcolor=blue,citecolor=blue,urlcolor=blue]{hyperref}
\usepackage{bookmark}
\setlist[enumerate,1]{label=(\arabic*),ref=\arabic*,font=\normalfont}
\setlist[enumerate,2]{label=(\alph*),font=\normalfont}
\numberwithin{equation}{section}
\newcommand{\F}{\mathbb F}
\newcommand{\PP}{\mathbb P}
\DeclareMathOperator{\Aut}{Aut}
\DeclareMathOperator{\GL}{GL}
\DeclareMathOperator{\PGL}{PGL}

\DeclareMathOperator{\PSL}{PSL}
\theoremstyle{plain}
\newtheorem{theorem}{Theorem}[section]
\newtheorem{proposition}[theorem]{Proposition}
\newtheorem{lemma}[theorem]{Lemma}
\newtheorem{corollary}[theorem]{Corollary}
\theoremstyle{remark}
\newtheorem{remark}[theorem]{Remark}

\begin{document}
\title[Galois quotients of a family of maximal curves]
{Kummer equations and genera\\ of all Galois quotients\\ of a family of maximal curves}
\date{}
\author[Liming Ma]{Liming Ma}
\address{School of Mathematical Sciences, University of Science and Technology of China,
Hefei, Anhui 230026, China}
\email{lmma20@ustc.edu.cn}
\author[Yipeng Wang]{Yipeng Wang}
\address{School of Mathematical Sciences, University of Science and Technology of China,
Hefei, Anhui 230026, China}
\email{jisunxingfu@mail.ustc.edu.cn}
\hypersetup{
  pdftitle={Kummer equations and genera of all Galois quotients of a family of maximal curves},
  pdfauthor={Liming Ma and Yipeng Wang}}
\begin{abstract}
For every prime power $q$ and even $n\ge4$, we give a Kummer equation
for each Galois quotient of $\mathcal X_{q,n}$, a maximal cyclic cover of
the projective line over $k=\F_{q^{2n}}$. For $q>2$, $\mathcal X_{q,n}$
represents a maximal element among $k$-maximal curves of genus at least two,
ordered by separable coverings over $\overline{k}$. Each subgroup $U$ of the full automorphism group is
determined by its image $S\le\PGL_2(q)$ on the projective line and by the
degree $\mu$ of the cyclic cover $\mathcal X_{q,n}/U\to\PP^1/S$. The quotient has genus
$(q^2-1-\nu(S))(\mu-1)/(2|S|)$, where $\nu(S)$ counts the elements of
$S$ whose order equals the characteristic. These parameters give the
complete genus spectrum. For odd $\mu$, we give an equation whose
right-hand side depends only on $q$ and $S$. For even $\mu$, formulas
for affine and nonsplit cyclic subgroups give every quotient in closed form.
\end{abstract}
\maketitle

\section{Introduction}
\label{b1:introduction}

\enlargethispage{-3pt}
Let \(k=\F_{\ell^2}\), where \(\ell\) is a prime power. A nonsingular,
projective, geometrically irreducible curve \(X/k\) is \emph{maximal}
if its number of \(k\)-rational points attains the Hasse--Weil upper
bound \(\#X(k)=\ell^2+1+2g(X)\ell\).
By Serre's theorem \cite[Proposition~6]{Lachaud1987}, every curve
covered over \(k\) by a \(k\)-maximal curve is itself \(k\)-maximal.
For infinitely many prime powers \(\ell\), the Hermitian curve over
\(k\) has two quotients of the same genus that are not \(k\)-isomorphic
\cite[Remark~4.1(ii)]{CHKT2000}. Thus the genus alone does not determine
the \(k\)-isomorphism class of a quotient. Explicit equations allow us
to compare individual quotients of the same genus.

For every prime power \(q\) and even \(n\ge4\), the curve \(\mathcal X_{q,n}\)
of our earlier preprint \cite{MWB1v2} is maximal over \(k=\F_{q^{2n}}\)
\cite[Theorem~1.1]{MWB1main}.\footnote{This paper revises and expands
\cite[Sections~5 and~6]{MWB1v2}, where Theorem~5.2 gives an equation using an
auxiliary point over \(\F_{q^4}\) and Proposition~6.1 gives a generator for
odd Kummer degree.}
For \(q>2\), every separable covering over \(\overline{k}\) from a
\(k\)-maximal curve to \(\mathcal X_{q,n}\) has degree one. In particular,
\(\mathcal H_{q^n}\) does not cover it over \(\overline{k}\)
\cite[Theorem~1.2 and Corollary~1.3]{MWB1main}.
Each Galois quotient \(\mathcal X_{q,n}/U\) is again maximal over \(k\).
We give its Kummer equation and the quotient map explicitly. Corollary~\ref{b1:complete-genus-spectrum}
and Table~\ref{b1:genus-parameter-table} give the complete genus spectrum.

Garcia, Stichtenoth, and Xing computed genera and equations for families
of Hermitian quotients \cite{GSX2000}. Plane models are known for
quotients by groups of prime order \cite{CKT2000} and of order \(p^2\)
in characteristic \(p\) \cite{GK2024}. For groups fixing a rational
point, \cite{BMXY2013} determines the genera in odd characteristic
and \cite{MW2026} gives smooth affine plane models in all characteristics.
Montanucci and Zini determined the complete genus spectrum for
\(\ell\equiv1\pmod4\) \cite{MZ2020}. In \cite{MWH0} we constructed plane models
for all Galois quotients of the Hermitian curve.

For the Suzuki curve, Giulietti, Korchm\'aros, and Torres gave genera
and plane models for several families of quotients \cite{GKT2006}.
For the Ree curve, \c{C}ak\c{c}ak and \"Ozbudak computed the genera of a
large family of Galois subfields \cite{CO2004}. Dummigan and Farwa
used a plane equation for one Ree quotient to construct exact
holomorphic differentials \cite{DF2014}. For \mbox{Skabelund's} maximal cyclic
covers of these two curves \cite{Skabelund2018}, quotient genera were
determined first for subgroups of direct product type \cite{GMQZ2018}
and subsequently for all subgroups \cite{BLM2023}.

For the Giulietti--Korchm\'aros (GK) curve \cite{GK2009}, quotient
genera and explicit equations were obtained for several families in
\cite{FG2012,GQZ2016}. Anbar, Bassa, and Beelen described all Galois
subfields of the Garcia--G\"uneri--Stichtenoth curves \cite{GGS2010}
for odd \(n\ge5\) and computed their genera \cite{ABB2017}.
For subfields of the Beelen--Montanucci (BM) curves \cite{BM2018},
see \cite{BDMZ2026,BM2020,MQ2022}.

Let \(q\) be a power of a prime \(p\), let \(n\ge4\) be even, and put
\(\ell=q^n\) and \(k=\F_{\ell^2}\). Choose \(c\in k^*\) with
\(c^\ell=-c\), and write
\[
 N=\ell+1,\qquad r=\frac{q^{n-1}-1}{q-1},\qquad
 A(X)=X^q-X,\qquad B(X)=1+(X^q-X)^{q-1}.
\]
Let \(\mathcal X_{q,n}\) be the nonsingular projective curve over \(k\) with function field
\begin{equation}
\label{b1:intro-model}
 F=k(u,z),\qquad z^N=f(u)=cA(u)B(u)^r.
\end{equation}
The same model gives the Hermitian curves for \(n=1,2\), the GK
curve for \(n=3\), and the BM curves for odd \(n\ge5\)
\cite[Section~2]{MWB1main}. For \(q=2\) and even \(n\ge4\),
\(\mathcal X_{2,n}\) is a cyclic quotient of \(\mathcal H_{2^n}\) over \(k\)
\cite[Proposition~3.14]{MWB1main}.

For a curve \(X/k\), put \(\bar X=X_{\overline{k}}\) and
\(\Aut(X)=\Aut_{\overline{k}}(\bar X)\).
In the companion paper \cite[Proposition~4.1 and Theorem~4.3]{MWB1main},
we determined \(G=\Aut(\mathcal X_{q,n})\) and showed that all its
elements are defined over \(k\). For each \(U\le G\), the quotient
\(\mathcal X_{q,n}/U\) is therefore defined over \(k\) and has
function field \(F^U\). The subgroup \(C=\operatorname{Gal}(F/k(u))\)
is cyclic of order \(N\) and central in \(G\).
The induced action on the points of the \(u\)-line gives the quotient
homomorphism \(\pi:G\longrightarrow\PGL_2(q)\) with kernel \(C\)
(Section~\ref{b1:automorphisms-section}).

Put \(d=|U\cap C|\), \(S=\pi(U)\), \(\omega=|S|\), and \(\mu=N/d\).
By Proposition~\ref{b1:subgroup-realization}, a pair \((d,S)\) with
\(d\mid N\) and \(S\le\PGL_2(q)\) occurs precisely when
\(\gcd(\mu,\omega)=1\), and then determines a unique subgroup \(U(d,S)\).

The orbit of \(\infty\) gives a quotient coordinate \(T\in\F_q(u)\) and
two monic polynomials \(\Phi_S,\Psi_S\in\F_q[X]\) from \(q,S\) alone.
Write \(O_\infty=S\cdot\infty\),
\(H=S_\infty\), \(h=|H|\), and \(m=|O_\infty|=\omega/h\). Put
\[
 P_H(X)=\prod_{\tau\in H}(X-\tau(0)),\qquad
 \Theta_S(X)=\prod_{a\in O_\infty\setminus\{\infty\}}(X-a).
\]
Define
\begin{equation}\label{b1:quotient-coordinates}
 T=\sum_{Hs\in H\backslash S}P_H(s(u)),\qquad
 V=\frac{z^{d\omega}}{\Theta_S(u)^{dh}}.
\end{equation}
Since \(P_H\) is \(H\)-invariant, the summand indexed by \(Hs\) is
well defined. Its only pole is \(s^{-1}(\infty)\), of order \(h\).
These poles are distinct and form \(O_\infty\), which \(T\) sends to infinity.
Up to a nonzero constant, \(V\) is the norm of \(z^d\) from \(F^{U\cap C}\)
to \(F^U\). We prove in Section~\ref{b1:kummer-equation} that
\([F^U:k(T)]=\mu\), and call \(\mu\) the \emph{Kummer degree} of the quotient.

The finite images under \(T\) of the zeros of \(A\) and \(B\) give the respective polynomials
\begin{equation}\label{b1:orbit-polynomials}
 \Phi_S(X)=\prod_{a\in\PP^1(\F_q)\setminus O_\infty}(X-T(a)),
 \qquad
 \Psi_S(X)=\prod_{a\in\F_{q^2}\setminus\F_q}(X-T(a)).
\end{equation}
Root multiplicities are the \(S\)-orbit sizes on \(\PP^1(\F_{q^2})\setminus O_\infty\). Empty products equal \(1\).

\begin{theorem}
\label{b1:main-quotients}
Let \(q\) be a prime power, let \(n\ge4\) be even, and let
\(U\le\Aut(\mathcal X_{q,n})\). Let \(T,V\) be as in \eqref{b1:quotient-coordinates} and
\(\Phi_S,\Psi_S\) as in \eqref{b1:orbit-polynomials}.
\begin{enumerate}
\item We have \(\F_q(u)^S=\F_q(T)\), and
\begin{equation}
\label{b1:intro-quotient-model}
 F^U=k(T,V),\qquad
 V^\mu=c^\omega\Phi_S(T)\Psi_S(T)^r.
\end{equation}
The polynomials \(\Phi_S,\Psi_S\) are monic over \(\F_q\), of degrees
\(q+1-m\) and \(q^2-q\), respectively.
\item Let \(\nu(S)\) be the number of elements of order \(p\) in \(S\),
where \(p\) is the characteristic. Then
\begin{equation}
\label{b1:intro-quotient-genus}
 g(F^U)=\frac{(q^2-1-\nu(S))(\mu-1)}{2\omega}.
\end{equation}
\end{enumerate}
\end{theorem}

For \(U=1\), we have \(T=u\) and \(V=z\), so
\eqref{b1:intro-quotient-model} recovers \eqref{b1:intro-model}.
For the full translation group \(S=\{u\mapsto u+b:b\in\F_q\}\),
we have \(H=S\), \(T=u^q-u\), and \(V=z^{dq}\).
On \(\F_q\), \(T\) vanishes. On \(\F_{q^2}\setminus\F_q\), it takes each
root of \(X^{q-1}+1\) exactly \(q\) times. Thus \(\Phi_S(X)=X^q\) and
\(\Psi_S(X)=(1+X^{q-1})^q\). Taking \(z_A=z^d\) gives \(z_A^q=V\)
and \(z_A^\mu=cT(1+T^{q-1})^r\). Since \(\gcd(q,\mu)=1\),
\(k(T,z_A)=k(T,V)\) by B\'ezout's identity.

For odd \(\mu\), we can choose a generator \(v_0\) of \(F^U/k(T)\) so that the right-hand side
depends only on \(q\) and \(S\). Proposition~\ref{b1:odd-kummer-generator} gives
\[
 v_0^\mu=R_{q,S}(T),\qquad
 R_{q,S}(X)^\omega=\frac{\Psi_S(X)^{q+1}}{\Phi_S(X)^{q^2-q}}.
\]
In \eqref{b1:odd-orbit-model}, the zeros and poles of \(R_{q,S}\in\F_q(X)\) are the images of the
\(S\)-orbits on \(\PP^1(\F_{q^2})\), with orders determined by the stabilizers. The quotient map
\(\PP^1_u/S\to\PP^1_u/\PGL_2(q)\) is given by \(t_0=R_{q,S}(T)\), where
\(t_0=B(u)^{q+1}/A(u)^{q^2-q}\) generates \(F^G\) (Corollary~\ref{b1:full-quotient-field}).
Its fiber product with \(v\mapsto v^\mu\) has normalization \(\mathcal X_{q,n}/U\).

For even \(\mu\), \(q\) and \(|S|\) are odd, so \(S\) fixes a point of \(\PP^1(\F_q)\) or is nonsplit cyclic
(Table~\ref{b1:genus-parameter-table}). Propositions~\ref{b1:affine-quotient-equations}
and~\ref{b1:torus-cyclic} give all such quotients.

\begin{remark}
\label{b1:relation-hermitian-quotients}
The finite zero corresponding to an orbit \(O\) in
\eqref{b1:intro-quotient-model} has order \(|O|\) or \(r|O|\), and the
pole at infinity has order \(N-m\). These orders are coprime to \(\mu\)
since \(m,|O|\mid |S|\) and \(\gcd(r|S|,\mu)=1\). For \(\mu>1\) the
orbit images are precisely the branch points, all totally ramified.
Burnside's orbit count and the Hurwitz formula yield \eqref{b1:intro-quotient-genus}.
\end{remark}

This article is organized as follows.
Section~\ref{b1:automorphisms-section} describes the group action.
Section~\ref{b1:quotient-equations-section} determines the subgroup lattice
and proves Theorem~\ref{b1:main-quotients}. Section~\ref{b1:explicit-quotient-families}
gives closed formulas and the Dickson polynomial map between dihedral quotients
(Proposition~\ref{b1:dihedral-models}\textup{(\ref{b1:dihedral-inclusion-map})}).

\section{The curve and its automorphisms}
\label{b1:automorphisms-section}

We use the action of \(G=\Aut(\mathcal X_{q,n})\) on the \(u\)-line
to determine the point stabilizers on \(\mathcal X_{q,n}\). We retain the
notation of Section~\ref{b1:introduction} and put \(\kappa=q^2-q\).
We follow \cite{Stichtenoth2009} for function fields. Morphisms and
isomorphisms are over \(k\) unless otherwise specified.

\subsection{The model and ramification}

For the exponents in \eqref{b1:intro-model} we have
\begin{equation}
\label{b1:exponent-data}
 N=\kappa r+q+1,\qquad \deg f=\ell.
\end{equation}
Since \(r=1+q+\cdots+q^{n-2}\) and \(n\) is even,
\begin{equation}
\label{b1:exponent-parity}
 r\equiv1\pmod{q+1},\qquad \gcd(r,N)=\gcd(r,q+1)=1.
\end{equation}
The identity \(A(X)B(X)=X^{q^2}-X\) gives
\begin{equation}
\label{b1:ab-factorization}
 A(X)=\prod_{a\in\F_q}(X-a),\qquad
 B(X)=\prod_{a\in\F_{q^2}\setminus\F_q}(X-a).
\end{equation}
Thus \(f\) has a simple zero at \(u=0\). Eisenstein's criterion
shows that \(Z^N-f(u)\) is irreducible over \(\overline{k}(u)\).
All \(N\)-th roots of unity belong to \(k\), so \(F/k(u)\) is
cyclic of degree \(N\).

The \(k\)-isomorphism class is independent of \(c\). For another choice
\(c'\), the ratio \(c'/c\in\F_\ell^*\) is the norm \(\lambda^N\) of some
\(\lambda\in k^*\). Replacing \(z\) by \(\lambda z\) gives the model with constant \(c'\).

\begin{theorem}[{\cite[Proposition~2.4 and Theorem~2.11]{MWB1main}}]
\label{b1:maximality}
The curve \(\mathcal X_{q,n}\) is maximal over \(k\), and
\begin{equation}
\label{b1:genus-formula}
 g(\mathcal X_{q,n})=\frac{(q^2-1)q^n}{2},\qquad
 \#\mathcal X_{q,n}(k)=q^{2n+2}+1.
\end{equation}
\end{theorem}

\begin{lemma}
\label{b1:ramification}
The places of \(k(u)\) corresponding to points of
\(\PP^1(\F_{q^2})\) are totally ramified in \(F/k(u)\), and the places above them are \(k\)-rational.
All other places are unramified.
\end{lemma}

\begin{proof}
The function \(f(u)\) has order \(1\) at each \(a\in\F_q\), order \(r\)
at each \(a\in\F_{q^2}\setminus\F_q\), and order \(-\ell\) at infinity
by \eqref{b1:exponent-data} and \eqref{b1:ab-factorization}. These orders
are coprime to \(N\) by \eqref{b1:exponent-parity} and \(N=\ell+1\).
The result follows from the Kummer ramification formula
\cite[Proposition~3.7.3]{Stichtenoth2009}.
\end{proof}

\subsection{Automorphisms and fixed points}

For \(M=\left(\begin{smallmatrix}\alpha&\beta\\\gamma&\delta\end{smallmatrix}\right)
\in\GL_2(q)\), write \(M(X)=(\alpha X+\beta)/(\gamma X+\delta)\).
The differences \(M(X)^{q^i}-M(X)\) for \(i=1,2\) and their ratio give
\begin{equation}
\label{b1:mobius-ab}
 A(M(X))=\frac{\det(M)A(X)}{(\gamma X+\delta)^{q+1}},\qquad
 B(M(X))=\frac{B(X)}{(\gamma X+\delta)^\kappa}.
\end{equation}

\begin{theorem}[{\cite[Proposition~4.1 and Theorem~4.3]{MWB1main}}]
\label{b1:automorphism-subgroup}
\label{b1:full-automorphism-group}
\begin{enumerate}
\item For every \(M\in\GL_2(q)\) and \(\lambda\in k^*\) with
\(\lambda^N=\det M\), the formulas
\begin{equation}
\label{b1:automorphism-action}
 \sigma_{M,\lambda}(u)=\frac{\alpha u+\beta}{\gamma u+\delta},
 \qquad \sigma_{M,\lambda}(z)=\frac{\lambda z}{\gamma u+\delta}
\end{equation}
define a \(k\)-automorphism of \(F\). Every \(\overline{k}\)-automorphism
of \(\overline{k}\,F\) is obtained from one of these maps by extension of constants.
\item Two pairs represent the same automorphism exactly when
\((M',\lambda')=(aM,a\lambda)\) for some \(a\in\F_q^*\).
In particular, \(|G|=Nq(q^2-1)\).
\end{enumerate}
\end{theorem}

We identify \(\sigma\in\Aut_k(F)\) with the curve automorphism whose
pullback is \(\sigma^{-1}\). On functions,
\(\sigma_{M,\lambda}\circ\sigma_{M',\lambda'}=\sigma_{M'M,\lambda'\lambda}\).
On points of the \(u\)-line, \(\sigma_{M,\lambda}\) acts by
\(a\mapsto M^{-1}(a)\). This gives the exact sequence
\begin{equation}
\label{b1:automorphism-projection}
 1\longrightarrow C\longrightarrow G
 \xrightarrow{\ \pi\ }\PGL_2(q)\longrightarrow 1,\qquad
 \pi(\sigma_{M,\lambda})=[M^{-1}].
\end{equation}
The kernel \(C=\operatorname{Gal}(F/k(u))\) of \(\pi\) consists of
\(u\mapsto u,\ z\mapsto\zeta z\) with \(\zeta^N=1\).
By \eqref{b1:automorphism-action} these scalings are central, and
\(G/C\cong\PGL_2(q)\) has trivial center. Hence \(C=Z(G)\).

For odd \(q\), the element of \(C\) sending \(z\) to \(-z\) is the
unique involution in \(G\) by \cite[Proposition~4.4(2)]{MWB1main}.

Since \(n\) is even, \(N\equiv2\pmod{q^2-1}\), and \(\gcd(N,q)=1\).
Hence
\begin{equation}
\label{b1:central-coprimality}
 \gcd\bigl(N,q(q^2-1)\bigr)=\gcd(N,2).
\end{equation}

\begin{lemma}[{\cite[Lemma~2.9]{MWB1main}}]
\label{b1:projective-fixed-points}
An element of order \(p\) in \(\PGL_2(q)\) has exactly one fixed point
on \(\PP^1(\overline{k})\), and that point lies in \(\PP^1(\F_q)\).
Every other nonidentity element has exactly two fixed points, both in
\(\PP^1(\F_{q^2})\).
\end{lemma}

\begin{lemma}
\label{b1:subgroup-orbits}
On \(\mathcal X_{q,n}(\overline{k})\), the points above
\(\PP^1(\F_q)\) and those above \(\F_{q^2}\setminus\F_q\) form the two
short \(G\)-orbits (of length less than \(|G|\)), denoted by
\(\Omega_1\) and \(\Omega_2\), respectively.
The stabilizer of a point \(P\) has order
\begin{equation}
\label{b1:known-stabilizers}
 |G_P|=
 \begin{cases}
 Nq(q-1),& P\in\Omega_1,\\
 N(q+1),& P\in\Omega_2,\\
 1,&P\notin\Omega_1\cup\Omega_2.
 \end{cases}
\end{equation}
\end{lemma}

\begin{proof}
By Lemma~\ref{b1:ramification}, each point of \(\PP^1(\F_{q^2})\) has
a unique point above it, fixed by \(C\). The action of
\(\PGL_2(q)\) is transitive on \(\PP^1(\F_q)\) and also on
\(\F_{q^2}\setminus\F_q\), since for \(a,b\) in the latter set, one can write
\(b=\lambda a+\eta\) with \(\lambda\in\F_q^*\), \(\eta\in\F_q\).
Surjectivity of \(\pi\) thus gives two \(G\)-orbits of lengths
\(q+1\) and \(q^2-q\). Their stabilizer orders follow from
\(|G|=Nq(q^2-1)\).

If \(P\) lies above a point outside \(\PP^1(\F_{q^2})\), then
Lemma~\ref{b1:projective-fixed-points} gives \(\pi(G_P)=1\), so
\(G_P\le C\). Since the Kummer covering is unramified at \(P\),
we have \(\lvert C_P\rvert=1\) and hence \(G_P=1\).
\end{proof}

\begin{corollary}
\label{b1:full-quotient-orbits}
\label{b1:full-quotient-field}
The fixed field of \(G\) is
\begin{equation}
\label{b1:full-group-quotient}
 F^G=k(t_0),\qquad t_0=\frac{B(u)^{q+1}}{A(u)^\kappa},
 \qquad [k(u):k(t_0)]=q(q^2-1).
\end{equation}
\end{corollary}

\begin{proof}
By \eqref{b1:mobius-ab}, replacing \(u\) by \(M(u)\) multiplies \(t_0\)
by \((\det M)^{-\kappa}=1\). Since \(A\) and \(B\) are coprime, \(t_0\)
has degree \((q+1)\kappa=|\PGL_2(q)|\) on the \(u\)-line. Hence
\(k(u)^{\PGL_2(q)}=k(t_0)\), and \(F^C=k(u)\) gives the assertion.
\end{proof}

\section{Equations and genera of the quotients}
\label{b1:quotient-equations-section}

We first determine the subgroup parameters \((d,S)\).
Sections~\ref{b1:kummer-equation} and~\ref{b1:all-quotient-genera-subsection}
prove parts~\textup{(1)} and~\textup{(2)} of Theorem~\ref{b1:main-quotients}
by constructing generators and counting \(S\)-orbits, respectively.

\subsection{Subgroup parameters}
For \(U\le G\), write
\begin{equation}
\label{b1:subgroup-parameters}
 D=U\cap C,\qquad d=|D|,\qquad
 \mu=N/d,\qquad S=\pi(U),\qquad \omega=|S|.
\end{equation}
Thus \(|U|=d\omega\). We call \((d,S)\) \emph{admissible} if
\(d\mid N\), \(S\le\PGL_2(q)\), and \(\gcd(N/d,|S|)=1\).
By \eqref{b1:central-coprimality}, every pair \((d,S)\) with odd \(\mu\) is
admissible. For even \(\mu\), we have odd \(q\), and the pair is admissible
exactly when \(|S|\) is odd.

\begin{proposition}
\label{b1:subgroup-realization}
A pair \((d,S)\) occurs in \eqref{b1:subgroup-parameters} if and only
if it is admissible. For each admissible pair the unique subgroup is
\[
 U(d,S)=\{\sigma\in\pi^{-1}(S):\sigma^{d|S|}=1\}.
\]
For any two admissible pairs,
\[
 U(d,S)\le U(d',S')\quad\Longleftrightarrow\quad
 d\mid d'\ \text{ and }\ S\le S'.
\]
\end{proposition}

\begin{proof}
An inadmissible pair \((d,S)\) has even \(\mu,\omega\), so \(q\) is odd.
Then \(N\equiv2\pmod4\) makes \(d\) odd. A subgroup \(U\) with these parameters
has even order, so it contains the unique involution of \(G\), which lies in \(C\)
\cite[Proposition~4.4(2)]{MWB1main}. This contradicts \(|U\cap C|=d\), since \(d\) is odd.

Now suppose that \(\gcd(\mu,\omega)=1\). Let \(D\) be the unique subgroup
of \(C\) of order \(d\), and put \(\widetilde S=\pi^{-1}(S)\).
By the Schur--Zassenhaus theorem, \(C/D\) has a complement \(\overline U\)
in \(\widetilde S/D\). Since \(C/D\) is central,
\(\widetilde S/D=(C/D)\times\overline U\), with factors of coprime
orders \(\mu\) and \(\omega\), respectively. Thus \(\overline U\)
consists precisely of the elements whose \(\omega\)-th power is one and is
the unique complement. Every subgroup \(U\) with parameters \((d,S)\)
satisfies \(U\cap C=D\) and projects onto \(S\), so \(U/D\) is such a
complement. Thus the inverse image of \(\overline U\) in \(\widetilde S\)
is the unique subgroup with these parameters. For \(\sigma\in\widetilde S\)
we have \(\sigma^\omega\in C\), so
\(\sigma^\omega\in D\) if and only if \(\sigma^{d\omega}=1\). This proves
the formula for \(U(d,S)\). If \(U(d,S)\le U(d',S')\), intersection with
\(C\) gives \(d\mid d'\), and projection gives \(S\le S'\). Conversely,
if \(d\mid d'\) and \(S\le S'\), then \(d|S|\mid d'|S'|\), and the
formula gives \(U(d,S)\le U(d',S')\).
\end{proof}

\subsection{The Kummer equation}
\label{b1:kummer-equation}

\begin{proof}[Proof of Theorem~\ref{b1:main-quotients}\textup{(1)}]
Let \(T,V\) be as in \eqref{b1:quotient-coordinates}. Each
\(g\in H=S_\infty\) has the form \(g(X)=aX+b\) with \(a^h=1\).
Since \(g\) permutes the multiset of values \(\tau(0)\) for
\(\tau\in H\), we have \(P_H(g(X))=a^h P_H(X)=P_H(X)\).
Consequently \(P_H(s(u))\) depends only on the coset \(Hs\).
Right multiplication by any element of \(S\) permutes \(H\backslash S\),
so \(T\) is \(S\)-invariant. Its summands have poles of order \(h\)
at the distinct points \(s^{-1}(\infty)\), so \(\deg T=h m=\omega\) and
\(\F_q(u)^S=\F_q(T)\). At \(u=\infty\) only the identity coset
contributes a pole. Since \(P_H\) is monic, \(T/u^h\) has value one
there. The polynomials \(\Phi_S,\Psi_S\) of \eqref{b1:orbit-polynomials}
are monic over \(\F_q\), since Frobenius preserves the two indexing
sets and \(T\) is defined over \(\F_q\).

To determine \(F^U/k(T)\), begin with \(F^D=k(u,z^d)\). For each
\(s\in S\), choose a lift \(\sigma_{M,\lambda}\in U\), so \(s=[M^{-1}]\).
By \eqref{b1:automorphism-action}, the corresponding factor in the norm
of \(z^d\) from \(F^D\) to \(F^U\) is \(\lambda^d z^d/(\gamma u+\delta)^d\).
The factor \(\gamma u+\delta\) vanishes at \(s(\infty)\) if that point
is finite, and is constant otherwise.
As \(s\) ranges over \(S\), each point of \(O_\infty\) occurs \(h\)
times. The norm of \(z^d\) is therefore a nonzero constant multiple
of \(V=z^{d\omega}/\Theta_S(u)^{dh}\), and \(V\in F^U\).
Since \(C\) is central, \(U\) is normal in \(CU\), and
\(F^{CU}=k(u)^S=k(T)\). Hence \(F^U/k(T)\) is cyclic with group
\(CU/U\cong C/D\) of order \(\mu\). A generator \(\rho\) of \(C\)
with \(\rho(z)=\zeta z\) multiplies \(V\) by \(\zeta^{d\omega}\).
The order of this scalar is \(\mu/\gcd(\mu,\omega)=\mu\), since
\((d,S)\) is admissible.
Hence \([k(T,V):k(T)]=\mu\) and \(k(T,V)=F^U\).

We compute the divisor of \(V^\mu=f(u)^\omega/\Theta_S(u)^{Nh}\) on the
\(T\)-line. On the \(u\)-line its orders at the points of
\(\PP^1(\F_q)\setminus O_\infty\) and \(\F_{q^2}\setminus\F_q\)
are respectively \(\omega\) and \(r\omega\). At each finite point of
\(O_\infty\) the order is \(\omega-Nh\). The order at infinity is the
same, since \(\deg f=N-1\), \(\deg \Theta_S=m-1\), and \(mh=\omega\).
All other orders are zero. For \(a\in\PP^1(\overline{k})\) with
\(S\)-orbit \(O\), the map \(u\mapsto T(u)\) has ramification index
\(|S_a|=\omega/|O|\) at \(a\). Thus on the \(T\)-line the finite zeros have
multiplicities \(|O|\) or \(r|O|\), respectively, and the unique pole
has order \(N-m\). Distinct orbits give distinct points on this line.
It follows that \(V^\mu\) is a constant multiple of
\(\Phi_S(T)\Psi_S(T)^r\). Since \(f\) has leading coefficient \(c\)
and \(\Theta_S\) is monic, \(V^\mu/T^{N-m}\) has value \(c^\omega\) at
\(u=\infty\). This gives \eqref{b1:intro-quotient-model}.
\end{proof}

Scaling the generator in \eqref{b1:intro-quotient-model} over \(k\)
removes \(c^\omega\) exactly when \(\mu\) is odd. Indeed, \(c^\omega\in(k^*)^\mu\)
if and only if the following power equals one.
\[
 (c^\omega)^{(\ell^2-1)/\mu}=(c^{\ell-1})^{d\omega}=(-1)^{d\omega}.
\]
In characteristic two, \((-1)^{d\omega}=1\) and \(N\) is odd.
For odd \(q\), we have \(N\equiv2\pmod4\), so \(d\) is even if \(\mu\)
is odd, while \(d\) and \(\omega\) are both odd if \(\mu\) is even.

For every \(\mu\) we can reduce the exponent of \(\Psi_S\) modulo \(\mu\).
Write \(r=r_1\mu+\bar r\) with \(0\le\bar r<\mu\). The generator
\(V/\Psi_S(T)^{r_1}\) gives the right-hand side
\(c^\omega\Phi_S(T)\Psi_S(T)^{\bar r}\) of degree \(q+1-m+\bar r\kappa\).

\subsection{The genera of all quotient curves}
\label{b1:all-quotient-genera-subsection}

\begin{proof}[Proof of Theorem~\ref{b1:main-quotients}\textup{(2)}]
In the tower \(F/F^U/F^{CU}\), the field \(F^{CU}=k(T)\) is rational
and \(F^U/F^{CU}\) is cyclic of degree \(\mu\). We compute the ramification
indices over \(\overline{k}\) from the stabilizers of geometric points. For every subgroup \(J\le G\), we have
\(\overline{k}\,F^J\subseteq (\overline{k}\,F)^J\). Extension of constants
preserves the degree \([F:F^J]=|J|\), so both fields have index \(|J|\)
in \(\overline{k}\,F\) and hence agree.

For \(a\in\PP^1(\F_{q^2})\),
Lemma~\ref{b1:ramification} gives a unique point
\(P\in\mathcal X_{q,n}(\overline{k})\) above \(a\). The stabilizer of \(P\) in \(CU\)
is the inverse image of \(S_a\) under \(CU\to S\), and its stabilizer
in \(U\) is the inverse image of \(S_a\) under \(U\to S\). The
quotient of the two stabilizer orders is therefore
\(N|S_a|/(d|S_a|)=\mu\). This is the ramification index of
\(\mathcal X_{q,n}/U\to\PP^1_T\) above \(T(a)\).
The action of \(G\) is free away from the points above
\(\PP^1(\F_{q^2})\) by Lemma~\ref{b1:subgroup-orbits}, so there is
no further ramification.
Let \(b(S)\) be the number of \(S\)-orbits on \(\PP^1(\F_{q^2})\).
As \(p\nmid\mu\), the Hurwitz genus formula
\cite[Theorem~3.4.13]{Stichtenoth2009} gives
\[
 2g(F^U)-2=-2\mu+b(S)(\mu-1).
\]
Of the nonidentity elements of \(S\),
those of order \(p\) fix one point of \(\PP^1(\F_{q^2})\), and the
others fix two by Lemma~\ref{b1:projective-fixed-points}.
Burnside's formula gives
\[
 b(S)=\frac{q^2+1+\nu(S)+2(\omega-1-\nu(S))}{\omega}
     =2+\frac{q^2-1-\nu(S)}{\omega}.
\]
Substitution yields \eqref{b1:intro-quotient-genus}.
\end{proof}

Write \(q=p^a\). In Table~\ref{b1:genus-parameter-table},
\(D_{2s}\) denotes a dihedral group of order \(2s\), and
\(\Lambda\rtimes C_s\) denotes the group of affine transformations
\(u\mapsto\lambda u+\beta\) with \(\lambda\in C_s\le\F_q^*\),
\(\beta\in\Lambda\le(\F_q,+)\), \(|\Lambda|=p^b\), and \(C_s\Lambda=\Lambda\).

\begin{corollary}
\label{b1:complete-genus-spectrum}
The genera of all Galois quotients of \(\mathcal X_{q,n}\) are given by
\eqref{b1:intro-quotient-genus} as \((|S|,\nu(S))\) ranges over
Table~\ref{b1:genus-parameter-table} and \(\mu\) ranges over the
divisors of \(N\) coprime to \(|S|\).
\end{corollary}

\begin{table}[!htbp]
\centering
\caption{Subgroup parameters for the genus spectrum, with \(q=p^a\).}
\label{b1:genus-parameter-table}
\small
\setlength{\tabcolsep}{4pt}
\renewcommand{\arraystretch}{1.35}
\begin{tabular}{r c c c c}
\hline
Row&\(S\)&Existence conditions&\(|S|\)&\(\nu(S)\)\\
\hline
(i)&\(1\)&Always&\(1\)&\(0\)\\
(ii)&\(C_s\)&\(s\ge2,\ s\mid q-1\) or \(s\mid q+1\)&\(s\)&\(0\)\\
(iii)&\(D_{2s}\)&\(s\ge2,\ s\mid q-1\) or \(s\mid q+1\)&\(2s\)&
\(\begin{cases}0,&p>2,\\s,&p=2\end{cases}\)\\[3pt]
(iv)&\(\Lambda\rtimes C_s\)&\(1\le b\le a,\ s\mid\gcd(p^b-1,q-1)\)&\(p^b s\)&\(p^b-1\)\\
(v)&\(\PSL_2(p^b)\)&\(b\mid a\)&
\(\dfrac{p^b(p^{2b}-1)}{\gcd(2,p^b-1)}\)&\(p^{2b}-1\)\\
(vi)&\(\PGL_2(p^b)\)&\(b\mid a\)&\(p^b(p^{2b}-1)\)&\(p^{2b}-1\)\\
(vii)&\(A_4\)&\(p>2\), or \(p=2,\ 2\mid a\)&\(12\)&
\(\begin{cases}3,&p=2,\\8,&p=3,\\0,&p>3\end{cases}\)\\[5pt]
(viii)&\(S_4\)&\(p>2\)&\(24\)&
\(\begin{cases}8,&p=3,\\0,&p>3\end{cases}\)\\[5pt]
(ix)&\(A_5\)&\(q\equiv0,\pm1\pmod5\)&\(60\)&
\(\begin{cases}15,&p=2,\\20,&p=3,\\24,&p=5,\\0,&p>5\end{cases}\)\\
\hline
\end{tabular}
\end{table}

\begin{proof}
Proposition~\ref{b1:subgroup-realization} gives exactly the divisors
\(\mu\) in the statement. The subgroup types and existence conditions
are those of \cite[Theorem~D]{Faber2023}, with overlaps in small
characteristic as in \cite[Remark~2.3]{Faber2023}.
For the affine row, a multiplier \(\lambda\) of order \(s>1\)
generates \(\F_{p^e}\) over \(\F_p\), where \(e\) is the order of
\(p\) modulo \(s\). A subspace \(\Lambda\subseteq\F_q\) of order \(p^b\) stable
under \(\lambda\) exists precisely when \(e\mid\gcd(a,b)\), or equivalently
\(s\mid\gcd(p^b-1,q-1)\). For \(s=1\), \(\Lambda\) may be any subspace of
\(\F_q\) of dimension \(b\) over \(\F_p\).

In the cyclic and dihedral rows \(p\nmid s\), and the only elements
of order \(p\) are the reflections in the dihedral case when \(p=2\).
In the affine row they are precisely the nonidentity translations,
since any affine transformation \(u\mapsto\lambda u+\beta\) with
\(\lambda\ne1\) is conjugate to \(u\mapsto\lambda u\). For \(S=\PGL_2(p^b)\) or
\(S=\PSL_2(p^b)\), the translations
of \(\F_{p^b}\) form a Sylow \(p\)-subgroup fixing \(\infty\).
Its conjugates correspond to the \(p^b+1\) points of the projective
line over \(\F_{p^b}\) and have pairwise trivial intersection, since
each nonidentity translation fixes a unique point. This gives
\(\nu(S)=(p^b+1)(p^b-1)\). For \(A_4,S_4,A_5\), the remaining entries
follow by counting permutations of order \(2,3\), or \(5\).
\end{proof}
\FloatBarrier

\section{Quotient models in closed form}
\label{b1:explicit-quotient-families}

We simplify the Kummer equation~\eqref{b1:intro-quotient-model} using the action of \(S\) on \(\PP^1\).
For fixed \(\mathcal X_{q,n}\) and fixed odd \(\mu\), one generator \(v_0\) serves for every \(S\)
(Proposition~\ref{b1:odd-kummer-generator}). We express \(t_0=v_0^\mu\) in a coordinate on \(\PP^1/S\).
For even \(\mu\), both \(q\) and \(|S|\) are odd, so \(S\) fixes a point of \(\PP^1(\F_q)\)
or is nonsplit cyclic (Table~\ref{b1:genus-parameter-table}).
Propositions~\ref{b1:affine-quotient-equations} and~\ref{b1:torus-cyclic} cover these cases.
Table~\ref{b1:closed-form-guide} lists the formulas requiring no orbit enumeration.

\subsection{A uniform model for odd Kummer degree}
\label{b1:uniform-odd-model}

For an admissible pair \((d,S)\), write \(U=U(d,S)\), \(D=U\cap C\),
and \(\omega=|S|\). Let
\(\mathcal O_1\) and \(\mathcal O_2\) be the sets of \(S\)-orbits on
\(\PP^1(\F_q)\) and \(\F_{q^2}\setminus\F_q\), respectively.
For each orbit \(O\), choose \(a_O\in O\) and put \(s_O=|S_{a_O}|\).
The coordinate \(T\) of \eqref{b1:quotient-coordinates} takes a finite
value on every orbit except \(O_\infty=S\cdot\infty\).

\begin{proposition}
\label{b1:odd-kummer-generator}
Suppose that \(\mu\) is odd and put
\begin{equation}
\label{b1:odd-kummer-generator-formula}
 v_0=(-c^d)^{\kappa/2}\frac{B(u)^d}{z^{d\kappa}}.
\end{equation}
\begin{enumerate}
\item For every generator \(t\) of \(k(u)^S\) over \(k\),
\(F^U=k(t,v_0)\) and \(v_0^\mu=t_0\), where
\(t_0=B(u)^{q+1}/A(u)^\kappa\).
\item For the coordinate \(T\) in \eqref{b1:quotient-coordinates}, we have \(v_0^\mu=R_{q,S}(T)\), with
\begin{equation}
\label{b1:odd-orbit-model}
 R_{q,S}(X)=
 \frac{\displaystyle\prod_{O\in\mathcal O_2}
      (X-T(a_O))^{(q+1)/s_O}}
      {\displaystyle\prod_{O\in\mathcal O_1\setminus\{O_\infty\}}
      (X-T(a_O))^{\kappa/s_O}} .
\end{equation}
The rational function \(R_{q,S}\) belongs to \(\F_q(X)\), has degree
\([\PGL_2(q):S]\), and is independent of \(n\) and \(c\). It satisfies
\[
 R_{q,S}(X)^\omega=\frac{\Psi_S(X)^{q+1}}{\Phi_S(X)^\kappa}.
\]
\end{enumerate}
\end{proposition}

\begin{proof}
The defining equation and the identity \(N=\kappa r+q+1\) give
\begin{equation}
\label{b1:full-quotient-power}
 \left(\frac{z^\kappa}{B(u)}\right)^N
 =\frac{c^\kappa A(u)^\kappa}{B(u)^{q+1}}=\frac{c^\kappa}{t_0}.
\end{equation}
Since \(d\mu=N\), \(c^N=-c^2\), and \(\mu\) is odd, we have
\((-c^d)^\mu=c^2\). Hence \(v_0^\mu=t_0\).

By \eqref{b1:central-coprimality}, the odd divisor \(\mu\) of \(N\)
is coprime to \(|\PGL_2(q)|\). Thus \(G_*=U(d,\PGL_2(q))\) exists.
The subgroup \(D\) fixes \(z^d\) and hence
\(v_0\). As \(t_0\in F^G\), the ratios \(\sigma(v_0)/v_0\) define a
homomorphism from \(G_*/D\cong\PGL_2(q)\) to the \(\mu\)-th roots of unity
in \(k\). Coprimality makes this homomorphism trivial. Thus
\(k(v_0)\subseteq F^{G_*}\), and equality follows from
\([k(v_0):k(t_0)]=\mu=[G:G_*]\) and \(F^G=k(t_0)\).

The group \(G_*\cap\pi^{-1}(S)\) projects onto \(S\) with kernel \(D\),
so it equals \(U(d,S)\) by Proposition~\ref{b1:subgroup-realization}.
The Galois correspondence gives
\[
 F^U=F^{G_*}F^{\pi^{-1}(S)}=k(v_0)\,k(u)^S=k(t,v_0).
\]
The degrees \(\mu\) and \([\PGL_2(q):S]\) are coprime, so the two fields
are linearly disjoint over \(k(t_0)\). Thus \(F^U/k(T)\) is the pullback
of \(v_0^\mu=t_0\) along \(\PP^1_u/S\to\PP^1_u/\PGL_2(q)\).

It remains to express \(t_0\) in terms of \(T\). On the \(u\)-line,
\(t_0\) has a zero of order \(q+1\) at each point of
\(\F_{q^2}\setminus\F_q\) and a pole of order \(\kappa\) at each point of
\(\PP^1(\F_q)\). On the \(T\)-line these
orders are divided by the ramification index \(s_O\). Distinct orbits
give distinct points, and \(O_\infty\) maps to \(T=\infty\).
This gives the finite factors in \eqref{b1:odd-orbit-model}.
At \(u=\infty\), the leading terms of \(t_0\) and \(T\) are
\(u^\kappa\) and \(u^h\), respectively, with \(h=|S_\infty|\).
Thus \(t_0\), as a rational function of \(T\), has leading coefficient one. The factors with their multiplicities are permuted by
the \(q\)-power Frobenius. The numerator has degree
\((q+1)(q^2-q)/\omega=[\PGL_2(q):S]\), and the denominator has smaller
degree since \(t_0\) has a pole at infinity.
Since \(s_O|O|=\omega\), the exponents of the monic factors in
\(R_{q,S}^\omega\) are \((q+1)|O|\) for \(O\in\mathcal O_2\) and
\(-\kappa|O|\) for \(O\in\mathcal O_1\setminus\{O_\infty\}\).
This gives \(R_{q,S}^\omega=\Psi_S^{q+1}/\Phi_S^\kappa\)
by \eqref{b1:orbit-polynomials}.
\end{proof}

\subsection{Affine and cyclic subgroups}
\label{b1:point-subgroups}

In the following models we may choose \(S\) up to conjugacy in
\(\PGL_2(q)\). For \(S'=gSg^{-1}\), choose \(\sigma\in G\) with
\(\pi(\sigma)=g\). Proposition~\ref{b1:subgroup-realization} gives
\(U(d,S')=\sigma U(d,S)\sigma^{-1}\), so applying \(\sigma^{-1}\) to
generators for \(F^{U(d,S')}\) gives generators for \(F^{U(d,S)}\).

Suppose that \(S\) fixes a point of \(\PP^1(\F_q)\). After conjugating
\(S\), we may assume that it fixes \(\infty\). Its translations form a normal subgroup
\(\Lambda\le(\F_q,+)\), and its multipliers form a cyclic subgroup
\(C_s\le\F_q^*\). If \(s>1\), choose \(u\mapsto\lambda u+\beta\) in \(S\)
with \(\lambda\) a generator of \(C_s\). Conjugating by the translation
that takes its fixed point \(\beta/(1-\lambda)\) to zero, we may assume
that \(u\mapsto\lambda u\) belongs to \(S\).
Thus \(S=\Lambda\rtimes C_s\) with \(C_s\Lambda=\Lambda\), including
the translation subgroups when \(s=1\).
Define
\[
 L_\Lambda(X)=\prod_{a\in \Lambda}(X-a),\qquad
 W_\Lambda(X)=\prod_{b\in L_\Lambda(\F_q)}(X-b).
\]
These polynomials are additive and belong to \(\F_q[X]\)
\cite[Lemma~3.1]{MW2026}.
Since \(L_\Lambda\) has kernel \(\Lambda\) on \(\F_q\), the composition
\(W_\Lambda(L_\Lambda(X))\) is monic of degree \(q\) and vanishes at every
element of \(\F_q\). Hence \(W_\Lambda(L_\Lambda(X))=X^q-X\).

\begin{proposition}
\label{b1:affine-quotient-equations}
Let \((d,S)\) be an admissible pair with \(S=\Lambda\rtimes C_s\)
as above, and put \(U=U(d,S)\). There is a polynomial
\(J_{\Lambda,s}\in\F_q[X]\) such that
\(W_\Lambda(Y)=Y J_{\Lambda,s}(Y^s)\).
The coordinate \(T\) in \eqref{b1:quotient-coordinates} is
\(L_\Lambda(u)^s\). We have \(F^U=k(T,z_A)\), where
\(z_A=z^{ds}\) and
\begin{equation}
\label{b1:affine-quotient-model}
 z_A^\mu=c^s T J_{\Lambda,s}(T)^s
 \bigl(1+T^{(q-1)/s}J_{\Lambda,s}(T)^{q-1}\bigr)^{rs}.
\end{equation}
The quotient has genus \(g(F^U)=(q^2-|\Lambda|)(\mu-1)/(2|\Lambda| s)\).
\end{proposition}

\begin{proof}
The action of \(C_s\) on \(\Lambda\setminus\{0\}\) is free,
so \(|\Lambda|\equiv1\pmod s\). For \(\lambda\in C_s\), this gives
\(L_\Lambda(\lambda X)=\lambda^{|\Lambda|}L_\Lambda(X)=\lambda L_\Lambda(X)\). Applying
\(W_\Lambda(L_\Lambda(X))=X^q-X\) at \(\lambda X\) gives
\[
 W_\Lambda(\lambda L_\Lambda(X))=(\lambda X)^q-\lambda X=\lambda W_\Lambda(L_\Lambda(X)),
\]
so \(W_\Lambda(\lambda Y)=\lambda W_\Lambda(Y)\). Comparison of coefficients yields
\(W_\Lambda(Y)=Y J_{\Lambda,s}(Y^s)\).

Since \(H=S\) and \(O_\infty=\{\infty\}\), the coordinates in
\eqref{b1:quotient-coordinates} are \(T=P_H(u)\) and
\(V=z^{d|S|}=z_A^{|\Lambda|}\). Each element of \(\Lambda\) occurs
with multiplicity \(s\) among the roots of \(P_H\), so \(T=L_\Lambda(u)^s\).
By Theorem~\ref{b1:main-quotients}, \(F^U=k(T,z_A^{|\Lambda|})\).
The map \(x\mapsto x^{|\Lambda|}\) is injective since \(|\Lambda|\)
is a power of \(p\). Thus \(U\) fixes \(z_A\), and \(F^U=k(T,z_A)\).
Substituting \(A(u)=L_\Lambda(u)J_{\Lambda,s}(T)\) into
\(z_A^\mu=f(u)^s\) gives \eqref{b1:affine-quotient-model}.
The genus follows from \eqref{b1:intro-quotient-genus} since
\(|S|=|\Lambda| s\) and \(\nu(S)=|\Lambda|-1\).
\end{proof}

For \(s=1\), equation~\eqref{b1:affine-quotient-model} becomes
\begin{equation}
\label{b1:translation-quotient-model}
 T=L_\Lambda(u),\qquad z_A=z^d,\qquad
 z_A^\mu=cW_\Lambda(T)\bigl(1+W_\Lambda(T)^{q-1}\bigr)^r.
\end{equation}
For \(\Lambda=\{0\}\), the quotients by subgroups of \(C\) have equation
\(z_A^\mu=cA(u)B(u)^r\) with \(T=u\). For \(\Lambda=\F_q\),
\(W_\Lambda(X)=X\), and we recover the translation example following
Theorem~\ref{b1:main-quotients}, of genus \((q-1)(\mu-1)/2\).

For odd \(\mu\), put \(E_{\Lambda,s}(X)=X^{(q-1)/s}J_{\Lambda,s}(X)^{q-1}\).
Since \(E_{\Lambda,s}(T)=A(u)^{q-1}\),
Proposition~\ref{b1:odd-kummer-generator} gives
\begin{equation}
\label{b1:affine-uniform-model}
 F^U=k(T,v_0),\qquad
 v_0^\mu=\frac{(1+E_{\Lambda,s}(T))^{q+1}}{E_{\Lambda,s}(T)^q}.
\end{equation}
For the full affine group \(S=\F_q\rtimes\F_q^*\), take
\(T=A(u)^{q-1}\). Then
\begin{equation}
\label{b1:borel-model}
 v_0^\mu=\frac{(1+T)^{q+1}}{T^q},\qquad
 g(F^U)=\frac{\mu-1}{2}.
\end{equation}

Proposition~\ref{b1:affine-quotient-equations} with \(\Lambda=\{0\}\)
also gives the split cyclic quotients. For the nonsplit case and the dihedral groups in
Section~\ref{b1:dihedral-subsection}, choose \(\theta\in\F_{q^2}\setminus\F_q\). The pointwise stabilizers
of \(\{0,\infty\}\) and \(\{\theta,\theta^q\}\) in \(\PGL_2(q)\)
are the split and nonsplit tori, cyclic of orders \(q-1\) and \(q+1\),
respectively. For a subgroup of the nonsplit torus, introduce the coordinate \(x\),
the constant \(\Delta\), and the polynomial \(H_q\) by
\[
 x=\frac{u-\theta}{u-\theta^q},\qquad
 \Delta=\theta-\theta^q,\qquad
 H_q(X)=\sum_{i=0}^{q-2}X^i.
\]
Set \(z_1=(x-1)z\) and \(c'=c\Delta\). Since
\(\Delta\in\F_{q^2}\subseteq\F_\ell\), we have \((c')^\ell=-c'\).
For \(s\mid q+1\), put \(e=(q+1)/s\) and
\(S=\{x\mapsto\zeta x:\zeta^s=1\}\).

\begin{proposition}
\label{b1:torus-cyclic}
Let \((d,S)\) be an admissible pair and put \(U=U(d,S)\).
With the coordinate \(y_s=x^s\) on \(\PP^1/S\) over \(k\), we have \(F^U=k(y_s,z_C)\), where
\(z_C=z_1^{ds}\) and
\begin{equation}
\label{b1:torus-cyclic-model}
 z_C^\mu=(c')^s y_s^r(y_s^e-1)^sH_q(y_s^e)^{rs}.
\end{equation}
The quotient has genus \(g(F^U)=(q^2-1)(\mu-1)/(2s)\).
\end{proposition}

\begin{proof}
Substitution of \(u=(\theta^q x-\theta)/(x-1)\) gives
\begin{equation}
\label{b1:torus-coordinate-factors}
 A(u)=\frac{\Delta(x^{q+1}-1)}{(x-1)^{q+1}},\qquad
 B(u)=\frac{xH_q(x^{q+1})}{(x-1)^\kappa}.
\end{equation}
Hence \(z_1^N=c'x^r(x^{q+1}-1)H_q(x^{q+1})^r\).
For \(\sigma_{M,\lambda}\in U\), the matrix \(M\) fixes \(\theta^q\), so
\(M(u)-\theta^q=(\alpha-\gamma\theta^q)(u-\theta^q)/(\gamma u+\delta)\).
Since \(z_1=-\Delta z/(u-\theta^q)\), formula~\eqref{b1:automorphism-action}
gives \(\sigma_{M,\lambda}(z_1)/z_1=\lambda/(\alpha-\gamma\theta^q)\in k^*\).
The homomorphism
\(U/D\to k^*,\ \sigma D\mapsto\sigma(z_1^d)/z_1^d\)
has image of order dividing \(s\), so \(z_C\in F^U\).
Since \(\gcd(\mu,s)=1\), we have
\(k(x,z_C)=k(x,z_1^d)=F^D\), and
\([F:k(y_s,z_C)]\le ds=|U|\). Hence \(F^U=k(y_s,z_C)\).
Now \(z_C^\mu=(z_1^N)^s\) gives \eqref{b1:torus-cyclic-model}.
Since \(s\mid q+1\), we have \(\nu(S)=0\), and the genus follows
from \eqref{b1:intro-quotient-genus}.
\end{proof}

For odd \(\mu\), equations~\eqref{b1:torus-coordinate-factors}
and \(\Delta^\kappa=-1\) give a second model by
Proposition~\ref{b1:odd-kummer-generator}, namely
\begin{equation}
\label{b1:torus-cyclic-odd-model}
 F^U=k(y_s,\widetilde z_C),\qquad \widetilde z_C=-v_0,\qquad
 \widetilde z_C^\mu=\frac{y_s^eH_q(y_s^e)^{q+1}}{(y_s^e-1)^\kappa}.
\end{equation}

\subsection{Dihedral subgroups}
\label{b1:dihedral-subsection}

Let \(S\) be dihedral with rotation subgroup of order \(s\ge2\).
Each element of \(\PGL_2(q)\) has order \(p\) or order dividing \(q-1\)
or \(q+1\). If \(p\mid s\), then \(s=p\), and the rotation subgroup has a
unique fixed point in \(\PP^1(\F_q)\). By normality, \(S\) fixes this point,
so Proposition~\ref{b1:affine-quotient-equations} applies.

If \(p\nmid s\), the rotation subgroup fixes two points, and \(S\) preserves
the pair by normality. They are both in \(\PP^1(\F_q)\) or form a conjugate
pair in \(\F_{q^2}\setminus\F_q\). By transitivity on pairs of each type,
we may take \(\{0,\infty\}\) with \(x_1=u\), or
\(\{\theta,\theta^q\}\) with \(x_{-1}=x\) as in Section~\ref{b1:point-subgroups}.
The pointwise stabilizer is cyclic, so the reflections interchange the pair.
Thus for \(\epsilon\in\{1,-1\}\),
\[
 S=\langle x_\epsilon\mapsto\zeta x_\epsilon,
 x_\epsilon\mapsto\eta/x_\epsilon\rangle,\qquad
 \operatorname{ord}(\zeta)=s\mid q-\epsilon,\qquad
 \eta^{q-\epsilon}=1.
\]
Put \(e=(q-\epsilon)/s\) and \(w=x_\epsilon^s+b/x_\epsilon^s\), where
\(b=\eta^s\) depends only on the reflection coset \(\eta\langle\zeta\rangle\).

Let \(D_j(X,b)\) denote the Dickson polynomial of the first kind with
parameter \(b\) \cite[Chapter~2]{LMT1993}. With \(D_0=2\) and
\(D_1=X\), these polynomials satisfy \(D_{j+1}=XD_j-bD_{j-1}\) for
\(j\ge1\) and the functional equation
\[
 D_j(\xi+b/\xi,b)=\xi^j+(b/\xi)^j.
\]
\begin{proposition}
\label{b1:dihedral-models}
Let \((d,S)\) be admissible for the above dihedral group, and put
\(U=U(d,S)\). Since \(|S|=2s\), the integer \(\mu\) is odd.
\begin{enumerate}
\item We have \(F^U=k(w,Z)\), where \(Z=v_0^2\) and
\begin{equation}
\label{b1:dihedral-dickson-model}
 Z^\mu=\frac{\bigl(D_{e(q+\epsilon)}(w,b)-2\bigr)^{q+1}}
 {\bigl(D_e(w,b)-2\bigr)^{q^2+1}}.
\end{equation}
\item\label{b1:dihedral-inclusion-map} Let \(S'\) be dihedral with the same
\(\epsilon,\eta\) and rotation order \(s'\) divisible by \(s\).
Put \(U'=U(d,S')\) and \(j=s'/s\). The quotient map
\(\mathcal X_{q,n}/U\to\mathcal X_{q,n}/U'\) has degree \(j\) and is
given by \((w,Z)\mapsto(D_j(w,b),Z)\).
\end{enumerate}
\end{proposition}

\begin{proof}
For \textup{(1)}, the invariant \(w\) has degree \(2s\) as
a rational function of \(x_\epsilon\), so \(k(u)^S=k(w)\).
Put \(\chi=x_\epsilon^{q-\epsilon}\).
In the split case,
\(A(u)^{q-1}=\chi(\chi-1)^{q-1}\) and
\(B(u)=({\chi}^{q+1}-1)/(\chi-1)\).
In the nonsplit case, use \eqref{b1:torus-coordinate-factors} with
\(H_q(\chi)=(\chi^{q-1}-1)/(\chi-1)\) and \(\Delta^\kappa=-1\).
Substitution in \(t_0=B(u)^{q+1}/A(u)^\kappa\) gives
\begin{equation}
\label{b1:dihedral-t0-expression}
 t_0=
 \begin{cases}
 \displaystyle\frac{({\chi}^{q+1}-1)^{q+1}}
 {{\chi}^q(\chi-1)^{q^2+1}},&\epsilon=1,\\[3mm]
 \displaystyle-\frac{\chi({\chi}^{q-1}-1)^{q+1}}
 {(\chi-1)^{q^2+1}},&\epsilon=-1.
 \end{cases}
\end{equation}
Apply the functional equation with \(\xi=x_\epsilon^s\). Since \(b^e=1\)
and \(x_\epsilon^{se}=\chi\), we obtain \(D_{ej}(w,b)=\chi^j+\chi^{-j}\)
and hence \(D_{ej}(w,b)-2=(\chi^j-1)^2/\chi^j\) for \(j\ge1\).
Taking \(j=1,q+\epsilon\) shows that for both values of \(\epsilon\), the
square of \eqref{b1:dihedral-t0-expression} equals the right-hand side of
\eqref{b1:dihedral-dickson-model}. Thus \(Z=v_0^2\) satisfies this equation. Since \(\mu\) is odd, \(v_0=Z^{(\mu+1)/2}/t_0\), so
Proposition~\ref{b1:odd-kummer-generator} gives \(F^U=k(w,v_0)=k(w,Z)\).

For \textup{(2)}, the common reflection and the inclusion of rotation
subgroups give \(S\le S'\). By Proposition~\ref{b1:subgroup-realization},
\([U':U]=j\). The functional equation with \(b'=b^j\) gives \(w'=D_j(w,b)\),
and \eqref{b1:odd-kummer-generator-formula} gives the same \(Z=v_0^2\) for fixed \(d\).
\end{proof}

By \eqref{b1:intro-quotient-genus}, the quotient has genus
\((q^2-1-\nu(S))(\mu-1)/(4s)\), where \(\nu(S)=0\) for odd
\(q\) and \(\nu(S)=s\) for even \(q\).

If \(\mu\mid q^2+1\), the same fixed field has the polynomial model
\begin{equation}
\label{b1:dihedral-polynomial-equation}
 F^U=k(w,Z_0),\qquad Z_0^\mu=D_{e(q+\epsilon)}(w,b)-2.
\end{equation}
For \(\mu>1\) this requires \(n\equiv2\pmod4\), since \(4\mid n\) gives \(\mu\mid\gcd(q^n+1,q^2+1)\mid2\), whereas \(\mu\) is odd.
To obtain the model, set \(J_1=D_{e(q+\epsilon)}(w,b)-2\) and
\(Z_1=Z(D_e(w,b)-2)^{(q^2+1)/\mu}\). Then \(Z_1^\mu=J_1^{q+1}\).
Since \(\mu\) is odd, \eqref{b1:central-coprimality} gives
\(\gcd(\mu,q+1)=1\). Choose integers \(i_1,i_2\) with
\(i_1(q+1)+i_2\mu=1\). The function \(Z_0=Z_1^{i_1}J_1^{i_2}\) satisfies
\(Z_0^\mu=J_1\) and \(Z_0^{q+1}=Z_1\), so \(k(w,Z_0)=k(w,Z)\).

\Needspace{7\baselineskip}
The inclusion of the pointwise stabilizer of each pair in its setwise
stabilizer gives a quotient map of degree two. To write it in coordinates, put
\[
 S_\epsilon=\{x_\epsilon\mapsto\zeta x_\epsilon:
 \zeta^{q-\epsilon}=1\},\qquad
 \widehat S_\epsilon=\langle S_\epsilon,
 x_\epsilon\mapsto x_\epsilon^{-1}\rangle.
\]
Here \(|\widehat S_\epsilon|=2(q-\epsilon)\), including the case
\(q=2,\epsilon=1\) where \(S_\epsilon\) is trivial.
Taking \(s=q-\epsilon\) gives \(e=b=1\) and \(w=\chi+\chi^{-1}\)
with \(\chi=x_\epsilon^{q-\epsilon}\).
For odd \(q\), take \(y=(\chi+1)/(\chi-1)\) and \(Y=y^2=(w+2)/(w-2)\).
For even \(q\), take \(y=\chi/(\chi+1)\) and \(Y=y^2+y=1/w\).
In these coordinates inversion sends \(y\) to \(-y\) and \(y+1\),
respectively. Thus \(k(u)^{S_\epsilon}=k(y)\) and
\(k(u)^{\widehat S_\epsilon}=k(Y)=k(w)\).
Define
\begin{equation}
\label{b1:conjugate-pair-polynomial}
 P_q(Y)=
 \begin{cases}
 \displaystyle Y^{(q+1)/2}(Y-1)
   \left(\sum_{i=0}^{(q-3)/2}Y^i\right)^{q+1},&q\text{ odd},\\[2mm]
 \displaystyle Y\left(\sum_{i=0}^{a-1}Y^{2^i-1}\right)^{q+1},&q=2^a,
 \end{cases}
\end{equation}
and
\begin{equation}
\label{b1:torus-split-function}
 Q_q(Y)=
 \begin{cases}
 \displaystyle\frac{Y^{(q+1)/2}(Y^{(q-1)/2}+1)^{q+1}}
 {(Y-1)^q},&q\text{ odd},\\[3mm]
 \displaystyle\frac{\left(1+\sum_{i=0}^{a-1}Y^{2^i}\right)^{q+1}}
 {Y^q},&q=2^a.
 \end{cases}
\end{equation}

\Needspace{6\baselineskip}
\begin{corollary}
\label{b1:conjugate-pair-quotients}
Let \((d,\widehat S_\epsilon)\) be admissible, and put
\(U_\epsilon=U(d,S_\epsilon)\), \(\widehat U_\epsilon=U(d,\widehat S_\epsilon)\).
Since \(|\widehat S_\epsilon|\) is even, \(\mu\) is odd. With
\(v_\epsilon=\epsilon v_0\), the fixed fields are
\(F^{U_\epsilon}=k(y,v_\epsilon)\) and
\(F^{\widehat U_\epsilon}=k(Y,v_\epsilon)\), where
\begin{equation}
\label{b1:conjugate-pair-models}
 v_\epsilon^\mu=\begin{cases}Q_q(Y),&\epsilon=1,\\P_q(Y),&\epsilon=-1.
 \end{cases}
\end{equation}
The quotient map \((y,v_\epsilon)\mapsto(Y,v_\epsilon)\) has degree two.
\end{corollary}

\begin{proof}
By Proposition~\ref{b1:subgroup-realization},
\(U_\epsilon\le\widehat U_\epsilon\) with index two.
For odd \(q\), we have \(\chi=(y+1)/(y-1)\) and
\[
 \chi-1=\frac{2}{y-1},\quad
 {\chi}^{q+1}-1=\frac{2(y^q+y)}{(y-1)^{q+1}},\quad
 \chi^{q-1}-1=-\frac{2(y^q-y)}{(y+1)(y-1)^q}.
\]
Also \(2^{q-1}=1\). For even \(q\), substituting \(\chi=y/(y+1)\)
gives \(\chi+1=1/(y+1)\) and
\[
 \chi^{q+1}+1=\frac{y^q+y+1}{(y+1)^{q+1}},\qquad
 \chi^{q-1}+1=\frac{y^{q-1}+1}{(y+1)^q}.
\]
Substitution in \eqref{b1:dihedral-t0-expression} gives
\begin{equation}
\label{b1:torus-pair-identities}
 t_0=
 \begin{cases}
 \displaystyle\epsilon\frac{(y^q+\epsilon y)^{q+1}}{(y^2-1)^q},
 &q\text{ odd},\\[2mm]
 \displaystyle\frac{(y^q+y+1)^{q+1}}{(y^2+y)^q},
 &q\text{ even},\ \epsilon=1,\\[2mm]
 \displaystyle\frac{(y^q+y)^{q+1}}{(y^2+y)^q},
 &q\text{ even},\ \epsilon=-1.
 \end{cases}
\end{equation}
Factoring \(y^q-y\) for odd \(q\), and using
\(y^q+y=\sum_{i=0}^{a-1}(y^2+y)^{2^i}\) for \(q=2^a\),
gives \eqref{b1:conjugate-pair-models}.
The fixed fields follow from Proposition~\ref{b1:odd-kummer-generator}.
\end{proof}

Formula~\eqref{b1:intro-quotient-genus} gives
\begin{equation}
\label{b1:conjugate-pair-genera}
 g(F^{U_\epsilon})=\frac{(q+\epsilon)(\mu-1)}2,\qquad
 g(F^{\widehat U_\epsilon})=
 \begin{cases}
 \dfrac{(q+\epsilon)(\mu-1)}4,&q\text{ odd},\\[1mm]
 \dfrac{(q+\epsilon-1)(\mu-1)}4,&q\text{ even}.
 \end{cases}
\end{equation}

\Needspace{10\baselineskip}
\subsection{Subgroups over a quadratic subfield}
\label{b1:subfield-subsection}

Suppose that \(q=q_0^2\), and regard \(\PGL_2(q_0)\) and
\(\PSL_2(q_0)\) as subgroups of \(\PGL_2(q)\) via matrices over
\(\F_{q_0}\). Put \(A_{q_0}=u^{q_0}-u\) and \(B_{q_0}=1+A_{q_0}^{q_0-1}\). Define
\[
 X_0=\frac{A_{q_0}^{q_0(q_0-1)}}{B_{q_0}^{q_0+1}},\qquad
 f_{q_0}(X)=\frac{(X^{q_0}+X-1)^{q_0^2+1}}{X^{q_0(q_0+1)}}.
\]
For odd \(q_0\), also put
\(W=A_{q_0}^{q_0(q_0-1)/2}/B_{q_0}^{(q_0+1)/2}\), so \(W^2=X_0\).

\begin{proposition}
\label{b1:square-subfield-models}
For an admissible pair \((d,\PGL_2(q_0))\), put
\(U_P=U(d,\PGL_2(q_0))\). Since \(\PGL_2(q_0)\) has even order,
\(\mu\) is odd.
\begin{enumerate}
\item The fixed field of \(U_P\) is given by
\begin{equation}
\label{b1:square-pgl-model}
 F^{U_P}=k(X_0,v_0),\qquad v_0^\mu=f_{q_0}(X_0).
\end{equation}
\item If \(q_0\) is odd, put \(U_L=U(d,\PSL_2(q_0))\). Then
\begin{equation}
\label{b1:square-psl-model}
 F^{U_L}=k(W,v_0),\qquad v_0^\mu=f_{q_0}(W^2).
\end{equation}
The quotient map \((W,v_0)\mapsto(W^2,v_0)\) has degree two.
\end{enumerate}
\end{proposition}

\begin{proof}
For \(M\in\GL_2(q_0)\), formula~\eqref{b1:mobius-ab} with \(q_0\) in place of
\(q\) gives \(X_0(M(u))=X_0(u)\).
For odd \(q_0\), the multiplier
\(W(M(u))/W(u)=(\det M)^{q_0(q_0-1)/2}=(\det M)^{(q_0-1)/2}\)
is the quadratic character of the determinant, with kernel \(\PSL_2(q_0)\)
in \(\PGL_2(q_0)\). The degrees of \(X_0\) and \(W\) equal the respective
group orders \(q_0(q_0^2-1)\) and \(q_0(q_0^2-1)/2\), so they generate
the fixed fields in \(k(u)\).

Put \(a=A_{q_0}^{q_0-1}\), so \(B_{q_0}=1+a\) and \(A(u)=A_{q_0}B_{q_0}\).
Using \(B_{q_0}^{q_0^i}=1+a^{q_0^i}\) for \(i=1,2\), we obtain
\[
 B(u)=1+a^{q_0+1}B_{q_0}^{q_0^2-1}
 =B_{q_0}^{q_0(q_0+1)}-a^{q_0}B_{q_0}^{q_0^2-1}-a^{q_0^2}
 =-B_{q_0}^{q_0(q_0+1)}(X_0^{q_0}+X_0-1).
\]
Moreover,
\[
 A(u)^\kappa
 =X_0^{q_0(q_0+1)}B_{q_0}^{q_0(q_0+1)(q_0^2+1)}.
\]
Consequently,
\begin{equation}
\label{b1:square-subfield-invariant}
 t_0=\frac{B(u)^{q+1}}{A(u)^\kappa}=f_{q_0}(X_0).
\end{equation}
Proposition~\ref{b1:odd-kummer-generator} now gives both fixed
fields and their equations. For odd \(q_0\), Proposition~\ref{b1:subgroup-realization} gives
\(U_L\le U_P\).
The relation \(W^2=X_0\) gives the stated map, whose degree is
\([U_P:U_L]=2\).
\end{proof}

Since \(\PGL_2(q_0)\) and \(\PSL_2(q_0)\) have \(q_0^2-1\)
elements of order \(p\),
formula~\eqref{b1:intro-quotient-genus} gives
\[
 g(F^{U_P})=\frac{q_0(\mu-1)}2,\qquad
 g(F^{U_L})=q_0(\mu-1)\quad(q_0\text{ odd}).
\]

Table~\ref{b1:closed-form-guide} collects the models in this section.
The second column gives a generator of \(k(u)^S\).

\begin{table}[!htbp]
\centering
\caption{Quotient models in closed form.}
\label{b1:closed-form-guide}
\small
\setlength{\tabcolsep}{4pt}
\renewcommand{\arraystretch}{1.3}
\begin{tabular}{p{2.3in} c c c}
\hline
Subgroup type and conditions&Generator&Equation&Range of \(\mu\)\\
\hline
Affine \(\Lambda\rtimes C_s\) (including split cyclic)&
\(L_\Lambda(u)^s\)&\eqref{b1:affine-quotient-model}&All admissible\\
Nonsplit cyclic \(C_s\), \(s\mid q+1\)&
\(y_s=x^s\)&\eqref{b1:torus-cyclic-model}&All admissible\\
Dihedral \(D_{2s}\), \(s\mid q-\epsilon\), \(\epsilon=\pm1\)&
\(w=x_\epsilon^s+b/x_\epsilon^s\)&\eqref{b1:dihedral-dickson-model}&Odd divisors of \(N\)\\
\(\PGL_2(q_0)\), \(q=q_0^2\)&
\(X_0\)&\eqref{b1:square-pgl-model}&Odd divisors of \(N\)\\
\(\PSL_2(q_0)\), \(q=q_0^2\), \(q_0\) odd&
\(W\)&\eqref{b1:square-psl-model}&Odd divisors of \(N\)\\
\hline
\end{tabular}
\smallskip

\parbox{\linewidth}{Equation~\eqref{b1:intro-quotient-model} applies to every row of Table~\ref{b1:genus-parameter-table}, as does
\eqref{b1:odd-orbit-model} for odd \(\mu\). The admissible divisors \(\mu\) of \(N\) are those coprime to \(|S|\).
The groups in the last three rows have even order.
For odd \(\mu\), the first two rows also admit
\eqref{b1:affine-uniform-model} and \eqref{b1:torus-cyclic-odd-model}.
Corollary~\ref{b1:conjugate-pair-quotients} gives the map
between the quotients by the pointwise and setwise stabilizers of
the corresponding pair.}
\end{table}

\FloatBarrier

\section*{Use of artificial intelligence}
The authors used OpenAI models (GPT-5.6 Sol, GPT-6 Astra, and GPT-6.2 Astra)
and Anthropic models (Claude Fable 5.2 and Claude Opus 5.5) to assist with
literature searches and with developing and simplifying proofs.
The authors used Google's Gemini 3.1 Pro and Gemini 4 Hydrogen to polish
the English. The authors take responsibility for the mathematical content
and the final text.

\Needspace{5\baselineskip}


\begin{thebibliography}{99}
\raggedbottom

\bibitem{ABB2017}
N.~Anbar, A.~Bassa, and P.~Beelen,
\href{https://doi.org/10.1016/j.ffa.2017.08.006}
{\emph{A complete characterization of Galois subfields of the generalized Giulietti--Korchm\'aros function field}},
Finite Fields Appl. \textbf{48} (2017), 318--330.

\bibitem{BMXY2013}
A.~Bassa, L.~Ma, C.~Xing, and S.~L.~Yeo,
\href{https://doi.org/10.1016/j.jcta.2013.04.001}
{\emph{Towards a characterization of subfields of the Deligne--Lusztig function fields}},
J. Combin. Theory Ser. A \textbf{120} (2013), no.~7, 1351--1371.

\bibitem{BDMZ2026}
P.~Beelen, T.~Drue, M.~Montanucci, and G.~Zini,
\href{https://doi.org/10.1007/s40993-026-00710-9}
{\emph{Non-isomorphic subfields of the BM and GGS maximal function fields}},
Res. Number Theory \textbf{12} (2026), Art.~22.

\bibitem{BLM2023}
P.~Beelen, L.~Landi, and M.~Montanucci,
\href{https://doi.org/10.1016/j.jnt.2022.07.008}
{\emph{Classification of all Galois subcovers of the Skabelund maximal curves}},
J. Number Theory \textbf{242} (2023), 46--72.

\bibitem{BM2018}
P.~Beelen and M.~Montanucci,
\href{https://doi.org/10.1112/jlms.12144}{\emph{A new family of maximal curves}},
J. London Math. Soc. (2) \textbf{98} (2018), no.~3, 573--592.

\bibitem{BM2020}
P.~Beelen and M.~Montanucci,
\href{https://doi.org/10.1016/j.ffa.2020.101669}{\emph{On subfields of the second generalization of the GK maximal function field}},
Finite Fields Appl. \textbf{64} (2020), Art.~101669.

\bibitem{CO2004}
E.~\c{C}ak\c{c}ak and F.~\"Ozbudak,
\href{https://doi.org/10.4064/aa115-2-3}
{\emph{Subfields of the function field of the Deligne--Lusztig curve of Ree type}},
Acta Arith. \textbf{115} (2004), no.~2, 133--180.

\bibitem{CHKT2000}
A.~Cossidente, J.~W.~P.~Hirschfeld, G.~Korchm\'aros, and F.~Torres,
\href{https://doi.org/10.1023/A:1001826520682}
{\emph{On plane maximal curves}},
Compositio Math. \textbf{121} (2000), no.~2, 163--181.

\bibitem{CKT2000}
A.~Cossidente, G.~Korchm\'aros, and F.~Torres,
\href{https://doi.org/10.1080/00927870008827115}{\emph{Curves of large genus covered by the Hermitian curve}},
Comm. Algebra \textbf{28} (2000), no.~10, 4707--4728.

\bibitem{DF2014}
N.~Dummigan and S.~Farwa,
\href{https://doi.org/10.1016/j.jalgebra.2013.11.016}
{\emph{Exact holomorphic differentials on a quotient of the Ree curve}},
J. Algebra \textbf{400} (2014), 249--272.

\bibitem{Faber2023}
X.~Faber,
\href{https://doi.org/10.1007/s44007-023-00051-4}{\emph{Finite $p$-irregular subgroups of $\mathrm{PGL}_2(k)$}},
La Matematica \textbf{2} (2023), no.~2, 479--522.

\bibitem{FG2012}
S.~Fanali and M.~Giulietti,
\href{https://doi.org/10.1515/ADVGEOM.2011.046}
{\emph{Quotient curves of the GK curve}},
Adv. Geom. \textbf{12} (2012), no.~2, 239--268.

\bibitem{GGS2010}
A.~Garcia, C.~G\"uneri, and H.~Stichtenoth,
\href{https://doi.org/10.1515/ADVGEOM.2010.020}{\emph{A generalization of the Giulietti--Korchm\'aros maximal curve}},
Adv. Geom. \textbf{10} (2010), no.~3, 427--434.

\bibitem{GSX2000}
A.~Garcia, H.~Stichtenoth, and C.-P.~Xing,
\href{https://doi.org/10.1023/A:1001736016924}{\emph{On subfields of the Hermitian function field}},
Compositio Math. \textbf{120} (2000), no.~2, 137--170.

\bibitem{GK2024}
B.~Gatti and G.~Korchm\'aros,
\href{https://doi.org/10.1016/j.ffa.2024.102450}
{\emph{Galois subcovers of the Hermitian curve in characteristic $p$ with respect to subgroups of order $p^2$}},
Finite Fields Appl. \textbf{98} (2024), Art.~102450.

\bibitem{GK2009}
M.~Giulietti and G.~Korchm\'aros,
\href{https://doi.org/10.1007/s00208-008-0270-z}{\emph{A new family of maximal curves over a finite field}},
Math. Ann. \textbf{343} (2009), no.~1, 229--245.

\bibitem{GKT2006}
M.~Giulietti, G.~Korchm\'aros, and F.~Torres,
\href{https://doi.org/10.4064/aa122-3-3}
{\emph{Quotient curves of the Suzuki curve}},
Acta Arith. \textbf{122} (2006), no.~3, 245--274.

\bibitem{GMQZ2018}
M.~Giulietti, M.~Montanucci, L.~Quoos, and G.~Zini,
\href{https://doi.org/10.1016/j.jnt.2017.12.005}
{\emph{On some Galois covers of the Suzuki and Ree curves}},
J. Number Theory \textbf{189} (2018), 220--254.

\bibitem{GQZ2016}
M.~Giulietti, L.~Quoos, and G.~Zini,
\href{https://doi.org/10.1016/j.jpaa.2016.04.004}
{\emph{Maximal curves from subcovers of the GK-curve}},
J. Pure Appl. Algebra \textbf{220} (2016), no.~10, 3372--3383.

\bibitem{Lachaud1987}
G.~Lachaud,
\emph{Sommes d'Eisenstein et nombre de points de certaines courbes
alg\'ebriques sur les corps finis},
C. R. Acad. Sci. Paris S\'er. I Math. \textbf{305} (1987), no.~16, 729--732.

\bibitem{LMT1993}
R.~Lidl, G.~L.~Mullen, and G.~Turnwald,
\emph{Dickson Polynomials}, Pitman Monographs and Surveys in Pure and
Applied Mathematics \textbf{65}, Longman Scientific \& Technical,
Harlow, 1993.

\bibitem{MW2026}
L.~Ma and Y.~Wang,
\href{https://arxiv.org/abs/2609.19095}
{\emph{Explicit equations of Galois subfields of Hermitian function
fields with respect to decomposition groups}},
arXiv:2609.19095, 2026.

\bibitem{MWB1v2}
L.~Ma and Y.~Wang,
\href{https://arxiv.org/abs/2609.19546v2}
{\emph{A new family of maximal curves not covered by the Hermitian curve}},
arXiv:2609.19546v2, 2026.

\bibitem{MWB1main}
L.~Ma and Y.~Wang,
\emph{New maximal elements among maximal curves},
companion preprint, 2026.

\bibitem{MWH0}
L.~Ma and Y.~Wang,
\href{https://arxiv.org/abs/2611.14073}
{\emph{Explicit plane models for all Galois quotients of the Hermitian curve}},
arXiv:2611.14073, 2026.

\bibitem{MQ2022}
E.~A.~R.~Mendoza and L.~Quoos,
\href{https://doi.org/10.1016/j.ffa.2021.101945}{\emph{Explicit equations for maximal curves as subcovers of the BM curve}},
Finite Fields Appl. \textbf{77} (2022), Art.~101945.

\bibitem{MZ2020}
M.~Montanucci and G.~Zini,
\href{https://doi.org/10.1016/j.jalgebra.2020.01.004}
{\emph{The complete list of genera of quotients of the $\F_{q^2}$-maximal Hermitian curve for $q\equiv1\pmod4$}},
J. Algebra \textbf{550} (2020), 23--53.

\bibitem{Skabelund2018}
D.~C.~Skabelund,
\href{https://doi.org/10.1090/proc/13753}
{\emph{New maximal curves as ray class fields over Deligne--Lusztig curves}},
Proc. Amer. Math. Soc. \textbf{146} (2018), no.~2, 525--540.

\bibitem{Stichtenoth2009}
H.~Stichtenoth,
\href{https://doi.org/10.1007/978-3-540-76878-4}{\emph{Algebraic Function Fields and Codes}}, second edition,
Graduate Texts in Mathematics \textbf{254}, Springer, Berlin, 2009.

\end{thebibliography}
\end{document}